\documentclass[11pt,reqno,oneside]{amsart}
\usepackage[T1]{fontenc}
\usepackage{lmodern,microtype,mathtools,amssymb}
\usepackage[a4paper,textwidth=155mm,textheight=237mm,centering]{geometry}
\usepackage{enumitem,etoolbox,needspace}
\usepackage[hidelinks,bookmarksnumbered,hypertexnames=false]{hyperref}
\usepackage{bm}
\hypersetup{pdftitle={Inverse problems for the small Davenport and Gao constants of finite groups with a cyclic subgroup of least prime index},pdfauthor={Yongke Qu}}
\makeatletter
\patchcmd{\@settitle}{\uppercasenonmath\@title}{}{}{}
\makeatother
\newtheorem{theorem}{Theorem}[section]
\newtheorem{lemma}[theorem]{Lemma}
\newtheorem{proposition}[theorem]{Proposition}
\newtheorem{corollary}[theorem]{Corollary}
\newtheorem*{claim}{Claim}
\theoremstyle{remark}
\newtheorem*{remark*}{Remark}
\DeclareMathOperator{\ord}{ord}
\DeclareMathOperator{\supp}{supp}
\newcommand{\FF}{\mathcal F}
\newcommand{\dd}{\mathsf d}
\newcommand{\EE}{\mathsf E}
\newcommand{\vv}{\mathsf v}
\DeclareMathOperator{\Stab}{stab}
\newcommand{\ZG}{\mathrm Z}
\newcommand{\CG}{\mathrm C}
\newcommand{\A}{\mathbf A}

\newcommand{\proofheading}[2]{%
  \par\Needspace{5\baselineskip}%
  \vspace{.5\baselineskip}%
  \noindent\textbf{#1}~#2\par\nobreak
  \vspace{.5\baselineskip}%
}
\numberwithin{equation}{section}
\setlist[enumerate]{leftmargin=*,topsep=4pt,itemsep=3pt}
\allowdisplaybreaks[1]
\title[Inverse problems for the small Davenport and Gao constants]{Inverse problems for the small Davenport and Gao constants of finite groups with a cyclic subgroup of least prime index}
\author{Yongke Qu}
\address{Department of Mathematics, Luoyang Normal University, Luoyang 471934, P.R. China}
\email{yongke1239@163.com}
\date{}
\begin{document}
\begin{abstract}
Let $G$ be a finite non-abelian group having a cyclic subgroup of index $p$, where $p$ is the smallest prime divisor of $|G|$. Let $\dd(G)$ and $\EE(G)$ denote the small Davenport constant and the Gao constant of $G$, respectively. Recently, Qu, Gao and Li proved that $\EE(G)=\dd(G)+|G|$ for every such group $G$. In this paper, we determine the structure of all product-one free sequences of length $\dd(G)$ over $G$ and of all sequences of length $\EE(G)-1$ over $G$ having no product-one subsequence of length $|G|$.
\end{abstract}
\maketitle
\section{Introduction and main result}
Let $G$ be a finite group written multiplicatively. A sequence over $G$ is a finite multiset of elements of $G$. We denote concatenation by a bold dot. Let $S=g_1\bm\cdot\ldots\bm\cdot g_\ell$ be a sequence over $G$. We say that $S$ is a \emph{product-one sequence} if there exists a permutation $\tau$ of $\{1,\ldots,\ell\}$ such that $g_{\tau(1)}\cdots g_{\tau(\ell)}=1$. If $S$ contains no nonempty product-one subsequence, then $S$ is said to be \emph{product-one free}.

The small Davenport constant $\dd(G)$ of $G$ is defined to be the maximal length of a product-one free sequence over $G$. The Gao constant $\EE(G)$ of $G$ is the smallest positive integer $t$ such that every sequence of length $t$ over $G$ contains a product-one subsequence of length $|G|$. In 1961, Erd\H{o}s, Ginzburg and Ziv \cite{egz1961} proved the following result for cyclic groups.

\begin{theorem}[Erd\H{o}s--Ginzburg--Ziv Theorem]\label{thm:egz}
Let $G$ be a cyclic group of order $n$. Then every sequence of length $2n-1$ over $G$ contains a product-one subsequence of length $n$.
\end{theorem}

Thus $\EE(C_n)=2n-1$, since the sequence consisting of $n-1$ copies each of $1$ and a generator of $C_n$ contains no such subsequence. In 1996, Gao \cite{gao1996} proved that $\EE(G)=\dd(G)+|G|$ for every finite abelian group $G$. In 2005, Zhuang and Gao \cite[Conjecture~2]{zhuanggao} conjectured that this equality holds for all finite groups.

Much of the work on this conjecture for non-abelian groups has concerned metacyclic groups. In 2007, Bass \cite{bass} verified it for dihedral and dicyclic groups and for non-abelian groups of order $pq$, where $p<q$ are primes. For groups with a cyclic subgroup of index two, subsequent work settled the split case \cite{abrsplit,orz} and certain non-split cases \cite{ribasnonsplit,yangzhangfeng}.

Let $p$ be the smallest prime divisor of $|G|=pn$. In 2015, Han \cite[Theorem~1.5]{han2015} verified the conjecture for non-abelian groups $G=C_p\ltimes_r C_n$ with $p\mid n$ (see also Han and Zhang \cite[Theorem~1.2]{hanzhang}). In 2023, Qu and Li \cite[Theorem~1.4]{qulidirect} treated the case $\gcd(p(r-1),n)=1$. In all these cases, $G$ has a cyclic subgroup of index $p$. More recently, Qu, Gao and Li \cite[Theorem~1.5]{qgl} unified and extended these results by proving the conjecture under this single hypothesis. For other recent results, see~\cite{bm,blmr,gs,qw,volkmann}.

For non-cyclic $G$, Qu, Li and Teeuwsen \cite[Theorem~1.1]{qlt2022} proved in 2022 that $\dd(G)\le n+p-2$, with equality if $G$ has a cyclic subgroup of index $p$. In 2025, they proved the converse \cite[Theorem~1.2 and Corollary~1.3]{qlt2025}. Combining these results, we obtain the following theorem.

\begin{theorem}\label{thm:direct}
Let $G$ be a finite non-cyclic group having a cyclic subgroup of order $n$ and of index $p$, where $p$ is the smallest prime divisor of $|G|=pn$. Then
\[
 \dd(G)=n+p-2\qquad\text{and}\qquad
 \EE(G)=\dd(G)+|G|=pn+n+p-2.
\]
\end{theorem}

Recently, Qu \cite[Corollary~1.5]{qu2026} established the sharp upper bound $\EE(G)\le pn+n+p-2$ for non-cyclic groups $G$ of order $pn$ and showed that equality holds precisely for those having a cyclic subgroup of index $p$.

The inverse problems for $\dd(G)$ and $\EE(G)$ ask for the structure of the product-one free sequences of length $\dd(G)$ and the sequences of length $\EE(G)-1$ having no product-one subsequence of length $|G|$, respectively.

For $G=C_n$ with $n\ge2$, we have $\dd(C_n)=n-1$. Every product-one free sequence of length $n-1$ consists of copies of a generator. In 2007, Savchev and Chen \cite{savchevchen} characterized all zero-sum free sequences of length greater than $n/2$ over $G$. Earlier, Yuster and Peterson \cite{yusterpeterson} and, independently, Bialostocki and Dierker \cite{bialostockidierker} showed that every sequence of length $2n-2$ over $G$ with no $n$-term product-one subsequence consists of $n-1$ copies each of $a,b\in G$ with $\langle ab^{-1}\rangle=G$. In 2015, Han \cite[Lemma~2.4(ii)]{han2015} extended this to sequences of length $(k+1)n-2$ with no $kn$-term product-one subsequence, $k\ge2$.

For finite abelian groups of rank two, the solution for $\dd(G)$ follows from the classification of minimal zero-sum sequences of maximal length in \cite[Theorem~3.1]{baginski} (see also~\cite{grynkiewiczaddendum}). In 2006, Gao and Zhuang \cite{gaozhuang2006} obtained a conditional result for $\EE(C_n\oplus C_n)$. In 2024, Hui, Huang and Li \cite{hhl} solved the inverse problem for $\EE(G)$ for all finite abelian groups of rank two.

For dihedral and dicyclic groups, Brochero Mart\'inez and Ribas \cite[Theorems~1.3 and~1.4]{brdihedral} solved the inverse problem for $\dd(G)$ in 2018. Two years later, Oh and Zhong \cite[Theorems~1.2 and~1.3]{dicyclic} solved it for $\EE(G)$. In 2022, Brochero Mart\'inez and Ribas \cite[Theorem~1.1]{brsplit} studied the inverse problem for $\dd(G)$ for the other non-abelian groups $C_2\ltimes_s C_n$. Here the generators may depend on the sequence (see the remark after Theorem~\ref{thm:inverse}). In 2023, Avelar, Brochero Mart\'inez and Ribas \cite[Theorem~1.7]{abrsplit} settled the case of $\EE(G)$ for these groups except for $S_3\times C_t$ with $t>1$ and $\gcd(t,6)=1$. Oh, Ribas, Zhao and Zhong \cite[Theorems~1.1 and~1.2]{orz} settled the remaining case in 2026. Meanwhile, Yang, Zhang and Feng \cite{yangzhangfeng} and Ribas \cite{ribasnonsplit} studied both problems for certain groups with a cyclic subgroup $H$ of index two such that $g^2$ is the unique involution of $H$ for some $g\notin H$.

In 2019, Brochero Mart\'inez and Ribas \cite[Theorem~1.2]{brprime} solved the inverse problem for $\dd(G)$ when $G=C_m\ltimes C_q$, $q$ is prime and the action on $C_q$ has order $m\ge2$. In 2022, Qu and Li \cite[Theorems~1.1 and~1.2]{quli} solved both problems for centerless groups with a cyclic subgroup of index $p$, including $G\cong S_3$. For $G=C_m\ltimes_s C_n$ with $s$ of order $m$ modulo every prime divisor of $n$, Wang and Zhao \cite[Theorem~1.2]{wangzhao} solved the inverse problem for $\dd(G)$ in 2026. Zhao and Li \cite[Theorem~1.3]{zhaoli} solved it for $\EE(G)$.

In this paper, we solve both inverse problems for all finite non-abelian groups having a cyclic subgroup of index $p$, where $p$ is the smallest prime divisor of the order of the group. For $g\in G$ and a nonnegative integer $k$, we denote by $g^{[k]}$ the sequence consisting of $k$ copies of $g$. The following is our main result.

\begin{theorem}\label{thm:inverse}
Let $G$ be a finite non-abelian group having a cyclic subgroup of order $n$ and of index $p$, where $p$ is the smallest prime divisor of $|G|=pn$. Let $S$ be a sequence over $G$.

\textup{(i)} Suppose that $|S|=\dd(G)=n+p-2$. Then $S$ is product-one free if and only if
\begin{equation}\tag{D}\label{D}
 S=y^{[n-1]}\bm\cdot T,\qquad \langle y\rangle=H,
\end{equation}
or $G\cong S_3$ and $S$ consists of the three distinct transpositions of $S_3$.

\textup{(ii)} Suppose that $|S|=\EE(G)-1=pn+n+p-3$. Then $S$ contains no product-one subsequence of length $|G|$ if and only if
\begin{equation}\tag{E}\label{E}
 S=a^{[k_1n-1]}\bm\cdot b^{[k_2n-1]}\bm\cdot T,
 \qquad a,b\in H,\quad \langle ab^{-1}\rangle=H,
\end{equation}
for some integers $k_1,k_2$ with $1\le k_1\le k_2\le p$ and $k_1+k_2=p+1$, or $G\cong S_3$ and $S$ consists of five copies of $1$ and the three distinct transpositions of $S_3$.

In each of \eqref{D} and \eqref{E}, $H$ is cyclic of order $n$ and is the unique subgroup of order $n$ containing all but at most $p-1$ terms of $S$. The remaining $p-1$ terms form a sequence $T$ over $xH$ for some $x\in G\setminus H$.
\end{theorem}

\begin{remark*}
For sequences of the form \eqref{D} or \eqref{E}, the subgroup $H$ is determined by $S$ and may vary with $S$. For instance, let $n=24$, $r=13$ and
\[
 G=C_2\ltimes_r C_n=\langle x,y\mid x^2=y^n=1,\ x^{-1}yx=y^r\rangle.
\]
Let $g=xy$. Since $g^2=y^{14}$ has order $12$ and $g\notin\langle y\rangle$, we have $\ord(g)=24$. If $x\in\langle g\rangle$, then $y=xg\in\langle g\rangle$ and hence $G=\langle g\rangle$, a contradiction. Thus both $y^{[23]}\bm\cdot x$ and $g^{[23]}\bm\cdot x$ are of the form \eqref{D}, with $H=\langle y\rangle$ and $H=\langle g\rangle$, respectively. Note that $x^{-1}gx=yx=g^{13}$. More generally, if $8\mid n$ and $r=1+n/2$, then $r^2\equiv1\pmod{n}$ and $\gcd(n,r+1)=2$. It follows that $(xy)^2=y^{r+1}$ has order $n/2$ and $(xy)^{n/2}=y^{n/2}$. Hence the same change of generators applies.
\end{remark*}

\section{Notation and preliminaries}\label{sec:common}

For real numbers $a,b$, let $[a,b]=\{i\in\mathbb Z:a\le i\le b\}$. For $g\in G$, we denote by $\ord(g)$ the order of $g$. If $A,B\subseteq G$, let $AB=\{ab:a\in A,\ b\in B\}$.

Let $\FF(G)$ denote the free abelian monoid with basis $G$. We regard a sequence over $G$ as an element of $\FF(G)$ and write
\[
 S=g_1\bm\cdot\ldots\bm\cdot g_\ell\in\FF(G),\qquad
 |S|=\ell,\qquad \vv_g(S)=|\{i\in[1,\ell]:g_i=g\}|.
\]
Here $|S|$ and $\vv_g(S)$ denote the length of $S$ and the multiplicity of $g$ in $S$, respectively. We write $\supp(S)=\{g\in G:\vv_g(S)>0\}$. For $T\in\FF(G)$, we say that $T$ is a subsequence of $S$, denoted by $T\mid S$, if $\vv_g(T)\le\vv_g(S)$ for every $g\in G$. In this case, $S\bm\cdot T^{[-1]}$ denotes the sequence obtained from $S$ by deleting the terms of $T$. For $X\subseteq G$, let $S_X$ be the subsequence of $S$ consisting of all the terms belonging to $X$. In particular, $S_{G\setminus X}=S\bm\cdot S_X^{[-1]}$. For $g\in G$, put $gS=(gg_1)\bm\cdot\ldots\bm\cdot(gg_\ell)$.

For a nonempty sequence $S$, let
\[
 \pi(S)=\{g_{\tau(1)}\cdots g_{\tau(\ell)}:\tau\text{ is a permutation of }[1,\ell]\}.
\]
If $S$ is empty, let $\pi(S)=\{1\}$. For every positive integer $k$, put
\[
 \Pi_k(S)=\bigcup_{\substack{T\mid S\\ |T|=k}}\pi(T)
 \qquad\text{and}\qquad
 \Pi(S)=\bigcup_{k=1}^\ell\Pi_k(S).
\]
In particular, $\Pi_k(S)=\varnothing$ for $k>|S|$. The sequence $S$ is product-one free if $1\notin\Pi(S)$. For an abelian group written additively, we use $\sigma(S)$ and $\Sigma_k(S)$ for the sum of the terms of $S$ and the set of all $k$-term subsums of $S$, respectively.

Let $H\le G$. A sequence $T$ over $G$ is called a \emph{product-$H$ sequence} if $\pi(T)\cap H\ne\varnothing$. A product-$H$ sequence of length $t$ is called a \emph{$t$-product-$H$ sequence}. For $H=\{1\}$, these are product-one and $t$-product-one sequences, respectively.

For a normal subgroup $M$ of $G$, let $\varphi_M:G\to G/M$ denote the canonical homomorphism. Every homomorphism $\varphi$ of groups extends to sequences by setting $\varphi(S)=\varphi(g_1)\bm\cdot\ldots\bm\cdot\varphi(g_\ell)$. A sequence $S$ is product-$M$ if and only if $\varphi_M(S)$ is product-one. If $G/M$ is abelian, this is equivalent to $\pi(S)\subseteq M$.

For $X\subseteq G$ and $H\le G$, let $\CG_H(X)$ denote the centralizer of $X$ in $H$. We write $\CG_H(x)$ for $\CG_H(\{x\})$. For subgroups $B,N$ of $G$, we write $G=B\ltimes N$ if $N\triangleleft G$, $G=BN$ and $B\cap N=\{1\}$. In $C_m\ltimes_r C_n$, the generators $x$ of $C_m$ and $y$ of $C_n$ satisfy $x^{-1}yx=y^r$.

\Needspace{10\baselineskip}
We first recall two inverse results for cyclic groups.

\begin{lemma}[{\cite[Theorem~1.1]{brdihedral}, \cite[Lemma~2.5(ii)]{quli}}]\label{cyclic-free}
Let $S$ be a sequence over $C_n$ with $n\geq 2$, and let $k$ be a positive integer.

\textup{(i)} If $|S|=n-1$ and $1\notin\Pi(S)$, then $S=y^{[n-1]}$ for some $y\in C_n$ with $\langle y\rangle=C_n$.

\textup{(ii)} If $|S|=(k+1)n-2$ and $1\notin\Pi_{kn}(S)$, then there exist two distinct elements $a,b\in C_n$ such that
\[
 S=a^{[k_1n-1]}\bm\cdot b^{[k_2n-1]}\qquad\text{and}\qquad
 \langle ab^{-1}\rangle=C_n,
\]
where $k_1,k_2$ are integers with $1\le k_1\le k_2\le k$ and $k_1+k_2=k+1$.
\end{lemma}

In their original paper, Erd\H{o}s, Ginzburg and Ziv \cite{egz1961} also showed that $\EE(G)\le 2n-1$ for every finite abelian group $G$ of order $n$. Olson \cite{olson1976} later extended this bound to all finite groups. Thus, for $|G|=n$ and $k\ge1$, every sequence of length $(k+1)n-1$ over $G$ contains $k$ disjoint $n$-product-one subsequences. The following lemma gives a version of this bound for sequences over a coset.

\begin{lemma}\label{lem:coset-bound}
Let $G$ be a finite group of order $n$ with $|G'|\le3$ and let $H$ be a subgroup containing $G'$. Let $k$ be a positive integer and let $S$ be a sequence of length $\ell=kn+|H|-1$ over a coset of $H$. Then $S$ contains a $kn$-product-one subsequence.
\end{lemma}
\begin{proof}
Since $S$ is a sequence over a coset of $H$, we write $S=g_1\bm\cdot\ldots\bm\cdot g_\ell$, where $g_i=gh_i$ with $g\in G$ and $h_i\in H$ for all $i\in[1,\ell]$. Let $S'=h_1\bm\cdot\ldots\bm\cdot h_\ell$. Then $S'$ is a sequence over $H$. Let $N=G'$ and $|H/N|=m$. Since $|S'|=kn+|H|-1$, we can apply Olson's theorem repeatedly in $H/N$ to write
\[
 S'=T_1'\bm\cdot\ldots\bm\cdot T_t'\bm\cdot R
 \qquad\text{and}\qquad
 S=gS'=T_1\bm\cdot\ldots\bm\cdot T_t\bm\cdot(gR),
\]
where $t=kn/m+|N|-1$ and, for each $i\in[1,t]$, $|T_i'|=m$, $\pi(T_i')\subseteq N$ and $T_i=gT_i'$. Since $G/N$ is abelian, we may choose $g^ma_i\in\pi(T_i)$ with $a_i\in N$.

Suppose first that $g^m$ centralizes $N$. Since $|H|=m|N|$ divides $kn$, we have $|N|\mid kn/m$. Olson's theorem in $N$ therefore gives $kn/m$ of the $t=kn/m+|N|-1$ terms $a_i$ with product $1$. The corresponding subsequences $T_i$ have total length $kn$ and admit an ordering with product $g^{kn}=1$.

Suppose now that $g^m$ does not centralize $N$. Then $N\cong C_3$ and $g^m$ acts on $N$ by inversion. Since $(g^m)^{kn/m}=1$ and inversion has order two on $N$, $kn/m$ is even. We can successively choose $kn/(2m)$ disjoint pairs of equal $a_i$, since at least four terms remain before each choice. Each pair gives $(g^ma_i)^2=g^{2m}$. The corresponding $kn/m$ subsequences $T_i$ have total length $kn$ and admit an ordering with product $g^{kn}=1$.
\end{proof}

The proof of the next lemma adapts the argument in \cite[proof of Theorem~1.5, Subsubcase~1.1.1]{qgl}. For a related argument in the quotient, see \cite[Lemma~3.2(i)]{zhaoli}.

\begin{lemma}\label{lem:product-lift}
Let $G$ be a finite group, and let $H\trianglelefteq G$ be a normal subgroup with $|H|\ge2$ and $|G/H|=bk$ for some positive integers $b,k$. Let $m=(k-1)|H|+\EE(H)-1$. If $S\in\FF(G)$ contains $m$ disjoint $b$-product-$H$ subsequences and
\[
 |S|\ge \EE(G/H)+b(m-k+1),
\]
then $S$ contains a $|G|$-product-one subsequence.
\end{lemma}
\begin{proof}
Write
\[
 S=g_1\bm\cdot\ldots\bm\cdot g_\ell=T_1\bm\cdot\ldots\bm\cdot T_m\bm\cdot R,
\]
where $\ell=|S|$ and each $T_i$ is a $b$-product-$H$ sequence. Let $n=|H|$ and choose $h_i\in\pi(T_i)\cap H$ for all $i\in[1,m]$. Put $L=h_1\bm\cdot\ldots\bm\cdot h_m\in\FF(H)$. Suppose that $S$ contains no $|G|$-product-one subsequence. As $bkn=|G|$, $L$ contains no $kn$-product-one subsequence. Since $|L|=(k-1)n+\EE(H)-1$, we may successively remove $k-1$ disjoint $n$-product-one subsequences, giving
\[ L=U_1\bm\cdot\ldots\bm\cdot U_{k-1}\bm\cdot L', \]
where each $U_i$ is an $n$-product-one sequence and $|L'|=\EE(H)-1$. Since $L$ contains no $kn$-product-one subsequence, $L'$ contains no $n$-product-one subsequence. For each $h\in H$, an $n$-product-one subsequence of $L'\bm\cdot h^{-1}$ must therefore use the appended term. A cyclic shift puts this term last without changing the product $1$. Hence $\Pi_{n-1}(L')=H$.

Let $W=U\bm\cdot L'$, where $U\mid U_1\bm\cdot\ldots\bm\cdot U_{k-1}$ and $|U|=(k-1)(n-1)$. Fix $u\in\pi(U)$. Then $H=u\Pi_{n-1}(L')\subseteq\Pi_{k(n-1)}(W)$. Let $X$ be the subsequence of $S$ obtained by replacing each term $h_i$ of $W$ by $T_i$. Thus $|X|=b(m-k+1)$ and $H\subseteq\Pi_{bk(n-1)}(X)$.

Since $|S\bm\cdot X^{[-1]}|\ge\EE(G/H)$, the remaining sequence contains a product-$H$ subsequence $T$ of length $|G/H|$. Choose $h\in\pi(T)\cap H$. As $h^{-1}\in\Pi_{bk(n-1)}(X)$ and $|G/H|+bk(n-1)=|G|$, we obtain $1\in\Pi_{|G|}(S)$, a contradiction.
\end{proof}

We shall also need the following inverse result for families of product-$K$ sequences.

\begin{lemma}\label{lem:product-subsequences}
Let $K$ be a finite normal subgroup of $G$ of order $n\ge2$. Let $k$ be a positive integer and put $m=(k+1)n-2$.

\textup{(i)} Let $T_1,\ldots,T_m$ be product-$K$ sequences over $G$ such that the concatenation of any $kn$ of them is not product-one. Then $K$ is cyclic and every term of every $T_i$ centralizes $K$. Moreover, if $G/K$ is abelian, then $K$ and the terms of $T_1\bm\cdot\ldots\bm\cdot T_m$ generate an abelian subgroup of $G$.

\textup{(ii)} Let $s\ge b\ge1$ be integers and let $S\in\FF(G)$ with $|S|\ge(m-1)b+s$. Suppose that every $s$-term subsequence of $S$ contains a $b$-product-$K$ subsequence and that $S$ contains no $bkn$-product-one subsequence. Then every family of at most $m$ disjoint $b$-product-$K$ subsequences of $S$ extends to $m$ such subsequences satisfying \textup{(i)}.

Suppose further that $G/K$ is abelian. If two disjoint $b$-product-$K$ subsequences of $S$ contain terms $u$ and $v$, respectively, with $uK\ne vK$, then
\[
 |S_{G\setminus C}|\le s-b-1,\qquad C=\CG_G(\langle K,u\rangle).
\]
\end{lemma}
\begin{proof}
\textup{(i)} Choose $a_i\in\pi(T_i)\cap K$ for each $i\in[1,m]$ and put $L=a_1\bm\cdot\ldots\bm\cdot a_m$. Then $1\notin\Pi_{kn}(L)$ by hypothesis. By Olson's theorem, we may successively remove $k-1$ disjoint $n$-product-one subsequences from $L$. The remaining $2n-2$ terms contain no $n$-product-one subsequence. If $K$ were non-cyclic, then $n\ge4$ and, by Qu \cite[Corollary~1.5]{qu2026}, $\EE(K)\le3n/2\le2n-2$, a contradiction. Thus $K$ is cyclic. By Lemma~\ref{cyclic-free}\textup{(ii)}, $L=x^{[k_1n-1]}\bm\cdot y^{[k_2n-1]}$ with $\langle xy^{-1}\rangle=K$, $1\le k_1\le k_2$ and $k_1+k_2=k+1$.

Fix distinct $i,j\in[1,m]$. For this pair, interchange $x$ and $y$ if necessary so that $a_i=x$. Put $z=xy^{-1}$ and write
\[
 L=a_i\bm\cdot a_j\bm\cdot x^{[q-1]}\bm\cdot y^{[n-1-q]}\bm\cdot R_q,
\]
taking the first two terms from positions $i$ and $j$. Since both multiplicities in $L$ are at least $n-1$, we may take any $q\in[1,n-1]$ if $a_i\ne a_j$ or $n=2$, and any $q\in[1,n-2]$ otherwise. As $\pi(L)=\{(xy)^{-1}\}$, we have
\[
 |R_q|=kn-2\qquad\text{and}\qquad \pi(R_q)=\{(a_i a_jz^q)^{-1}\}.
\]
The concatenation of $T_i$, $T_j$ and the $kn-2$ sequences $T_s$ corresponding to the terms $a_s$ of $R_q$ is not product-one. Thus $1\notin\pi(T_i\bm\cdot T_j)\pi(R_q)$, so $a_i a_jz^q\notin\pi(T_i\bm\cdot T_j)$. Since $\ord(z)=n$, it follows that
\[
 \pi(T_i\bm\cdot T_j)\cap K\subseteq\{a_i a_j,a_i a_jz^{-1}\},
\]
with $\pi(T_i\bm\cdot T_j)\cap K=\{a_i a_j\}$ if $a_i\ne a_j$ or $n=2$.

For each $i$, choose $j$ with $a_j\ne a_i$. Then $(\pi(T_i)\cap K)a_j\subseteq\{a_i a_j\}$, whence $\pi(T_i)\cap K=\{a_i\}$. Given $g\mid T_i$, choose an ordering of $T_i$ with product $a_i$ and write
\[
 T_i=U\bm\cdot g\bm\cdot V,\qquad cgd=a_i,\qquad c\in\pi(U),\quad d\in\pi(V).
\]
The cyclic shifts $g\bm\cdot V\bm\cdot U$ and $V\bm\cdot U\bm\cdot g$ give the products $gdc$ and $dcg$, respectively. Both are conjugate to $a_i$ and hence lie in $K$ by normality. Thus $gdc=dcg=a_i$. Inserting $T_j$ after $g$ in $g\bm\cdot V\bm\cdot U$ gives $ga_jdc\in\pi(T_i\bm\cdot T_j)\cap K$, whence $ga_jdc=a_i a_j=a_jgdc$. Thus $g$ commutes with both $a_i$ and $a_j$ and centralizes $\langle a_i,a_j\rangle=K$.

Suppose now that $G/K$ is abelian. Then $\pi(T_i)\subseteq K$ and hence $\pi(T_i)=\{a_i\}$ for every $i$. Thus the terms of each $T_i$ commute pairwise, as is seen by interchanging adjacent terms. For distinct $i,j$, let $g\mid T_i$, $h\mid T_j$ and put $\delta=(gh)^{-1}hg\in K$. Place $g$ last in $T_i$ and $h$ first in $T_j$. Since all terms centralize $K$, interchanging $g$ and $h$ gives the product $a_i a_j\delta$. Reversing the roles of the two sequences gives $a_i a_j\delta^{-1}$. If $\delta\ne1$, the two products must both equal $a_i a_jz^{-1}$, with $n\ge3$. Thus $\delta=\delta^{-1}=z^{-1}$, contrary to $\ord(z)=n\ge3$. Thus $gh=hg$.

\Needspace{4\baselineskip}
\textup{(ii)} Write $S=T_1\bm\cdot\ldots\bm\cdot T_h\bm\cdot R$, where $T_1,\ldots,T_h$ are the given disjoint $b$-product-$K$ subsequences. As long as $h<m$, we have $|R|=|S|-hb\ge s$, so we can choose a further $b$-product-$K$ subsequence from $R$. This extends the family to $m$ such subsequences. The concatenation of any $kn$ of them has length $bkn$ and hence cannot be product-one. Thus \textup{(i)} applies.

Suppose that $G/K$ is abelian and let $T_1,T_2$ be disjoint $b$-product-$K$ subsequences of $S$ containing $u,v$, respectively, with $uK\ne vK$, and put $C=\CG_G(\langle K,u\rangle)$. Extending this pair and applying \textup{(i)}, we see that all terms of $T_1\bm\cdot T_2$ lie in $C$. Suppose that $|S_{G\setminus C}|\ge s-b$ and choose $R'\mid S_{G\setminus C}$ of length $s-b$. Let $U=T_2\bm\cdot v^{[-1]}\bm\cdot u$, where $u$ is the chosen term of $T_1$. Then $U\bm\cdot R'$ has a $b$-product-$K$ subsequence $V$, since $U\bm\cdot R'\mid S$ and $|U\bm\cdot R'|=|U|+|R'|=b+(s-b)=s$. As $|U|=b$ and the product of $U$ modulo $K$ is $uv^{-1}K\ne K$, $V$ must contain a term of $R'$. If $u\mid V$, then extend $V$ alone. Otherwise $V$ is disjoint from $T_1$, so extend $V$ and $T_1$ together. In either case, \textup{(i)} implies that all terms of $V$ lie in $C$, a contradiction.
\end{proof}

To estimate the products obtained by selecting elements from distinct sets in a finite abelian group, we use the following theorem of DeVos, Goddyn and Mohar.

\begin{theorem}[DeVos--Goddyn--Mohar {\cite[Theorem~1.3]{dgm}}]\label{thm:dgm}
Let $\A=(A_1,\ldots,A_b)$ be a sequence of nonempty subsets of a finite abelian group $G$. For $r\in[1,b]$, let
\[
 P=\Pi^r(\A)=\bigcup_{1\le i_1<\cdots<i_r\le b} A_{i_1}\cdots A_{i_r}
\]
and let $M=\Stab(P)=\{g\in G:gP=P\}$. For each $Q\in G/M$, put $V_Q=\{i\in[1,b]:A_i\cap Q\ne\varnothing\}$. Then
\begin{equation}\label{eq:dgm}
 |P|\ge |M|\left(1-r+\sum_{Q\in G/M}\min\{r,|V_Q|\}\right).
\end{equation}
\end{theorem}

Taking $r=b$ in \eqref{eq:dgm}, we obtain Kneser's Theorem for $P=A_1\cdots A_b$ and $M=\Stab(P)$, namely
\[
 \frac{|P|}{|M|}\ge 1+\sum_{i=1}^b\left(\frac{|A_iM|}{|M|}-1\right),
\]
since $|A_iM|/|M|$ is the number of cosets of $M$ meeting $A_i$.

\begin{corollary}\label{cor:dgm}
With the notation of Theorem~\ref{thm:dgm}, suppose that
\[
 \frac{|P|}{|M|}\le r\qquad\text{and}\qquad \sum_{Q\in G/M}|V_Q|\ge r+\frac{|P|}{|M|}.
\]
Then there is a unique coset $Q\in G/M$ with $|V_Q|>r$, and
\[
 \sum_{Q'\ne Q}|V_{Q'}|\le \frac{|P|}{|M|}-1.
\]
In particular, $Q^r\subseteq P$ and at least $b-|P|/|M|+1$ of the sets $A_i$ lie in $Q$.

Let $x_i\in G$ for $i\in[1,b]$ and $\mathrm{id}_G\in\Gamma\subseteq\operatorname{Aut}(G)$. Suppose $M$ is $\Gamma$-invariant and $A_i=\{\gamma(x_i):\gamma\in\Gamma\}$ for every $i\in[1,b]$. Then
\[
 \bigl|\{i\in[1,b]:x_i\in Q\}\bigr|=|V_Q|\ge \sum_{Q'\in G/M}|V_{Q'}|-\frac{|P|}{|M|}+1.
\]
\end{corollary}
\begin{proof}
By \eqref{eq:dgm},
\[
 \sum_{Q'\in G/M}\min\{r,|V_{Q'}|\}\le r+\frac{|P|}{|M|}-1<\sum_{Q'\in G/M}|V_{Q'}|.
\]
Thus some $|V_Q|$ exceeds $r$, and the other counts sum to at most $|P|/|M|-1<r$. This proves uniqueness and bounds the number of sets meeting $G\setminus Q$. Choosing an element of $Q$ from each of $r$ distinct sets gives $P\cap Q^r\ne\varnothing$, so $Q^r\subseteq P$ since $PM=P$.

For the last assertion, $b\ge r\ge |P|/|M|$, so some $A_i$ lies in $Q$. Since $\Gamma$ contains the identity, $x_i\in Q$ and hence $\gamma(Q)=\gamma(x_i)M=Q$ for every $\gamma\in\Gamma$. Thus $x_j\in Q$ if and only if $j\in V_Q$. The result follows from the bound on $\sum_{Q'\ne Q}|V_{Q'}|$.
\end{proof}

The following application of Theorem~\ref{thm:dgm} concerns subsets invariant under a group of automorphisms.

\Needspace{10\baselineskip}
\begin{lemma}\label{lem:invariant-sets}
Let $G$ be a nontrivial finite abelian group and $\Gamma\le\operatorname{Aut}(G)$. Suppose that an integer $d\ge2$ divides the size of every $\Gamma$-orbit in $G\setminus\{1\}$, and put $t=(|G|-1)/d$. Let $k$ be a positive multiple of $|G|$ and let $A_0,\ldots,A_{k+t-2}$ be nonempty $\Gamma$-invariant subsets of $G$ such that
\[
 1\notin A_0\Pi^{k-1}(A_1,\ldots,A_{k+t-2}).
\]
Suppose also that for every proper subgroup $U<G$, at most $k+|U|-2$ of the sets $A_0,\ldots,A_{k+t-2}$ are contained in $U$. Then exactly $k-1$ of the sets are $\{1\}$, and each of the remaining $t$ sets has trivial stabilizer and contains exactly $d$ nonidentity elements.
\end{lemma}
\begin{proof}
Put $\ell=k+t-2$, $P=\Pi^{k-1}(A_1,\ldots,A_\ell)$, $M=\Stab(P)$ and $q=|G/M|$. Since $1\notin A_0\Pi^{k-1}(A_1,\ldots,A_\ell)=A_0P$, we have $P\cap A_0^{-1}=\varnothing$. Thus $|P|+|A_0|\le |G|$ and $M<G$. Since each $A_i$ is $\Gamma$-invariant, so are $P$ and its stabilizer $M$. A nonidentity orbit of size $a$ in $G/M$ lifts to a union of nonidentity orbits in $G$, so $d\mid a|M|$ and hence $d\mid a$ since $d\mid |G|-1$.

Let $w=\bigl|\{i\in[1,\ell]:A_i\nsubseteq M\}\bigr|$. Each such $A_i$ meets at least $d$ nonidentity cosets. We show that $|V_Q|\le k-2$ whenever $Q\ne M$. Suppose to the contrary that $|V_Q|\ge k-1$ for some $Q\ne M$. For each $\gamma\in\Gamma$, we have $\gamma(A_i\cap Q)=A_i\cap\gamma(Q)$ for all $i\in[1,\ell]$, so $V_{\gamma(Q)}=V_Q$. The orbit of $Q$ has at least $d$ cosets, each contributing $k-1$ to the sum in \eqref{eq:dgm}. Hence
\[
 \frac{|P|}{|M|}\ge 1-(k-1)+d(k-1)=1+(d-1)(k-1)\ge |G|,
\]
since $d\ge2$ and $k\ge |G|$. This contradicts $|P|<|G|$.

Thus every coset other than $M$ contributes its full count in \eqref{eq:dgm}. These counts sum to at least $dw$, and $|V_M|\ge\ell-w$ since the remaining $\ell-w$ sets lie in $M$. Hence
\begin{equation}\label{eq:orbit-minimum}
 \frac{|P|}{|M|}\ge 2-k+dw+\min\{k-1,\ell-w\}
 =\min\{1+dw,t+(d-1)w\}.
\end{equation}
The right side is strictly increasing in $w$. If $|M|>1$, then $|M|,q\ge d+1$ by counting orbits in $M$ and $G/M$. Since exactly $\ell-w$ of $A_1,\ldots,A_\ell$ are contained in $M$, the hypothesis with $U=M$ gives $\ell-w\le k+|M|-2$. Thus $w\ge\ell-(k+|M|-2)=t-|M|$, whence
\[
 |P|/|M|\ge 1+d(t-|M|)=|M|(q-d)\ge q,
\]
a contradiction. Thus $M=\{1\}$.

By the hypothesis with $U=\{1\}$, at most $k-1$ of $A_0,\ldots,A_\ell$ equal $\{1\}$. Hence $w\ge\ell-(k-1)=t-1$. On the other hand, $|P|\le |G|-|A_0|\le dt$. If $w>t$, then both $1+dw$ and $t+(d-1)w$ exceed $dt$, contrary to \eqref{eq:orbit-minimum}. Thus $w\in\{t-1,t\}$.

\proofheading{Case 1.}{$w=t$.}
Exactly $\ell-t=k-2$ of $A_1,\ldots,A_\ell$ equal $\{1\}$. By \eqref{eq:orbit-minimum},
\[
 |G|-1=dt\le |P|\le |G|-|A_0|\le |G|-1.
\]
Thus $|A_0|=1$. Since $A_0$ is $\Gamma$-invariant and every nonidentity orbit has at least $d\ge2$ elements, $A_0=\{1\}$. Hence exactly $k-1$ of $A_0,\ldots,A_\ell$ equal $\{1\}$.

Since $M=\{1\}$ and $|V_Q|\le k-2$ for $Q\ne M$, \eqref{eq:dgm} gives
\[
 dt=|P|\ge 2-k+\min\{k-1,|V_M|\}
       +\sum_{i=1}^{\ell}|A_i\setminus\{1\}|
 \ge 2-k+(k-2)+dt=dt.
\]
The $k-2$ copies of $\{1\}$ give $|V_M|\ge k-2$, and each of the other $t$ sets contains at least $d$ nonidentity elements. Equality forces $|V_M|=k-2$, so none of these $t$ sets contains $1$, and each has size $d$. For each such $A_i$, the order of $\Stab(A_i)$ divides $d$ since $A_i$ is a union of cosets of $\Stab(A_i)$. It also divides $|G|$, so $\Stab(A_i)=\{1\}$ since $d\mid |G|-1$.

\proofheading{Case 2.}{$w=t-1$.}
Exactly $\ell-(t-1)=k-1$ of $A_1,\ldots,A_\ell$ equal $\{1\}$. The hypothesis with $U=\{1\}$ therefore gives $A_0\ne\{1\}$. Since $A_0$ contains a nonidentity $\Gamma$-orbit, $|A_0|\ge d$. By \eqref{eq:orbit-minimum},
\[
 |G|-d=1+d(t-1)\le |P|\le |G|-|A_0|\le |G|-d.
\]
Thus $|A_0|=d$ and $1\notin A_0$. As in Case~1, $|\Stab(A_0)|\mid\gcd(d,|G|)=1$, so $\Stab(A_0)=\{1\}$.

Since $t-1\le k-1$, we may choose any subfamily of the remaining $t-1$ sets among $A_1,\ldots,A_\ell$ and complete the selection to $k-1$ sets using the $k-1$ copies of $\{1\}$. Thus
\[
 P=\prod_{i=1}^{\ell}(\{1\}\cup A_i).
\]
Since $\Stab(P)=\{1\}$, each factor has trivial stabilizer. By Kneser's Theorem,
\[
 1+d(t-1)=|P|\ge 1+\sum_{i=1}^{\ell}|A_i\setminus\{1\}|\ge 1+d(t-1).
\]
Equality shows that each of the $t-1$ sets contains exactly $d$ nonidentity elements. If $1\in A_i$ for such a set, then $A_i$ itself is a factor of $P$ and has trivial stabilizer. Otherwise $|A_i|=d$, so $|\Stab(A_i)|$ divides both $d$ and $|G|$ and hence equals $1$.
\end{proof}

To apply Lemma~\ref{lem:invariant-sets} to products of conjugacy classes, we use the following insertion lemma. For $x\in G$, write $x^G$ for its conjugacy class in $G$. Part~\textup{(i)} of the lemma extends \cite[Lemmas~3.4 and~3.5]{qgl}.

\begin{lemma}\label{lem:insertion}
Let $H$ be an abelian normal subgroup of a finite group $G$. Let $T=g_1\bm\cdot\ldots\bm\cdot g_\ell\in\FF(G)$ and $R=x_1\bm\cdot\ldots\bm\cdot x_b\in\FF(H)$. Put $a=g_1\cdots g_\ell$, and let
\[
 W=\{g_{j+1}\cdots g_\ell:0\le j\le\ell\},\qquad
 A_i=\{w^{-1}x_iw:w\in W\}\quad(i\in[1,b]),
\]
where the empty product belongs to $W$.

\textup{(i)} For $r\in[1,b]$ we have
\[
 a\Pi^r(A_1,\ldots,A_b)\subseteq
 \bigcup_{\substack{U\mid R\\ |U|=r}}\pi(T\bm\cdot U).
\]
If $a\in H$ and $W$ meets every coset of $\CG_G(H)$, then
\[
 a^G x_1^G\cdots x_b^G\subseteq\pi(T\bm\cdot R).
\]
These inclusions remain valid if each selected $x_i$ on the right is replaced by a sequence having $x_i$ as a product.

\Needspace{9\baselineskip}
\textup{(ii)} Suppose $|H|\ge2$. Let $k$ be a positive integer and $r\in[|H|-1,\min\{b,k|H|-1\}]$. Suppose that $R$ contains no $k|H|$-product-one subsequence and that $\Pi^r(A_1,\ldots,A_b)\ne H$. Then either
\begin{equation}\label{eq:insertion-bound}
 \sum_{i=1}^b (|A_i|-1)\le (k+1)|H|-3-b,
\end{equation}
or there is a nontrivial proper subgroup $M$ of $H$ such that
\[
 b\le k|H|+|M|+|H/M|-4.
\]
\end{lemma}
\begin{proof}
\textup{(i)} For $0\le j\le\ell$, put $w_j=g_{j+1}\cdots g_\ell$ and let $u_j$ be the product of the terms inserted after the first $j$ terms of $T$, with $u_j=1$ if no term is inserted there. Then
\[
 u_0g_1u_1\cdots g_\ell u_\ell=a\prod_{j=0}^\ell(w_j^{-1}u_jw_j).
\]
For each selected $x_i$, choose $j$ independently and insert $x_i$ after the first $j$ terms of $T$. Since the conjugates lie in $H$ and commute, the identity above gives the first inclusion. The same argument applies if each $x_i$ is replaced by a sequence with product $x_i$.

Now suppose $a\in H$ and $W$ meets every coset of $C=\CG_G(H)$. Since $H$ is normal, so is $C$, and conjugation on $H$ depends only on the $C$-coset. Let $W'=\{v_j:0\le j\le\ell\}$, where $v_0=1$ and $v_j=g_1\cdots g_j$ for $j\in[1,\ell]$. Since $v_jw_j=a\in H\le C$, we have $v_jC=w_j^{-1}C$. Thus $W'$ also meets every coset of $C$. Moving the first $j$ terms to the end gives $v_j^{-1}av_j$, so the shifted products exhaust $a^G$. Let $W'_j$ and $W_j$ denote the sets corresponding to $W'$ and $W$ for this cyclic shift. Since $a\in C$, we have $W'_j C=v_j^{-1}W'C=G$. As $v_j^{-1}av_j\in H$, it follows as above that $W_j$ meets every coset of $C$. Inserting all $b$ terms in each shift now gives the second inclusion.

\textup{(ii)} Put $P=\Pi^r(A_1,\ldots,A_b)$ and $M=\Stab(P)$. Since $P$ is a proper subset of $H$ and a union of $M$-cosets, we have
\[
 \frac{|P|}{|M|}\le |H/M|-1\le |H|-1\le r.
\]
As $H$ is abelian and $R$ contains no $k|H|$-product-one subsequence, Lemma~\ref{lem:coset-bound} gives $|R_Q|\le k|H|+|M|-2$ for every $Q\in H/M$.

We first show that if $M\ne\{1\}$, then $b\le k|H|+|M|+|H/M|-4$. Suppose to the contrary that $M\ne\{1\}$ and $b\ge k|H|+|M|+|H/M|-3$. Since each $A_i$ meets at least one coset of $M$ and $r\le k|H|-1$, we have
\[
 \sum_{Q\in H/M}|V_Q|\ge b\ge k|H|+|M|+|H/M|-3
 \ge (k|H|-1)+(|H/M|-1)\ge r+\frac{|P|}{|M|}.
\]
By Corollary~\ref{cor:dgm}, at least $b-|P|/|M|+1$ of the sets $A_i$ are contained in a single coset $Q$. Since $x_i\in A_i$ for every $i$, we obtain
\[
 |R_Q|\ge b-\frac{|P|}{|M|}+1
 \ge b-(|H/M|-1)+1\ge k|H|+|M|-1,
\]
contradicting the upper bound on $|R_Q|$.

Suppose now that $M=\{1\}$. If \eqref{eq:insertion-bound} fails, then $\sum_{i=1}^b(|A_i|-1)>(k+1)|H|-3-b$. Thus
\[
 \sum_{Q\in H/M}|V_Q|=\sum_{i=1}^b|A_i|\ge(k+1)|H|-2
 =(k|H|-1)+(|H|-1)\ge r+|P|.
\]

Conjugation by each $w\in W$ induces an automorphism of $H$ preserving $M$. Since $1\in W$ and $A_i=\{w^{-1}x_iw:w\in W\}$, the last assertion of Corollary~\ref{cor:dgm} gives a coset $Q=\{x\}$ with
\[
 |R_Q|=|V_Q|\ge\sum_{i=1}^b|A_i|-|P|+1
 \ge (k+1)|H|-2-(|H|-1)+1=k|H|.
\]
These $k|H|$ copies of $x$ have product $x^{k|H|}=1$, a contradiction. This proves \eqref{eq:insertion-bound}.
\end{proof}

\begin{corollary}\label{cor:insertion}
Under the hypotheses of Lemma~\ref{lem:insertion}\textup{(ii)}, let $p$ be the smallest prime divisor of $|G|$. If $b\ge k|H|+p+|H|/p-3$, then \eqref{eq:insertion-bound} holds.
\end{corollary}
\begin{proof}
For every nontrivial proper subgroup $M$ of $H$, both $|M|$ and $|H/M|$ are at least $p$. Thus $(|M|-p)(|H/M|-p)\ge0$, so $|M|+|H/M|\le p+|H|/p$. This excludes the second alternative in Lemma~\ref{lem:insertion}\textup{(ii)}.
\end{proof}

\Needspace{11\baselineskip}
\section{Sequences over groups with a cyclic subgroup of index \texorpdfstring{$p$}{p}}\label{sec:concentration}

We first establish some structural properties of the group $G$ in Theorem~\ref{thm:inverse}.
\enlargethispage*{\baselineskip}

\begin{lemma}\label{lem:structure}
Let $G$, $p$ and $n$ be as in Theorem~\ref{thm:inverse}, and let $H=\langle y\rangle$ be a cyclic subgroup of $G$ of order $n$. Write $N=G'$, $Z=\ZG(G)$ and $C_p^2=C_p\times C_p$.

\textup{(i)} We have $H\triangleleft G$, $G/H\cong C_p$ and $n=mn_0$, where $m=|N|$ and $n_0=|Z|$. For each $x\in G\setminus H$, let $x^{-1}yx=y^r$. Then
\[
 \CG_H(x)=Z,\qquad n_0=\gcd(r-1,n),\qquad N=\langle y^{n_0}\rangle,\quad Z=\langle y^m\rangle.
\]
If $n_0=1$, then $\ord(x)=p$, $G=\langle x\rangle\ltimes H$ and $\gcd(p(r-1),n)=1$.

\textup{(ii)} Suppose that $G$ has no quotient isomorphic to $C_p^2$. Then $\gcd(m,pn_0)=1$ and there exists a cyclic subgroup $B=\langle c\rangle$ of $G$ such that
\[
 G=B\ltimes N,\qquad B\cong G/N\cong C_{pn_0},\qquad H=Z\times N.
\]
Moreover, conjugation by $c$ has order $p$ on $N$ and on each subgroup of $N$ of prime order. In particular, each prime divisor of $m$ is congruent to $1$ modulo $p$.

\Needspace{6\baselineskip}
\textup{(iii)} Let $\varphi:G\to C_p^2$ be an epimorphism with kernel $K$. Then $|\varphi(H)|=p$ and
\[
 N\le K=H^p,\qquad |K|=n/p\ge p,\qquad n_0\le n/p.
\]
For every subgroup $U\le C_p^2$ of order $p$, $\varphi^{-1}(U)$ has order $n$ and contains $K$ as a cyclic subgroup of index $p$.
\end{lemma}
\begin{proof}
\textup{(i)} By Lam \cite[Theorem~1]{lam2004}, $H\triangleleft G$ and hence $G/H\cong C_p$. If $Z\not\le H$, then $G=HZ$ is abelian, a contradiction. Thus $Z\le H$. Fix $x\notin H$. The endomorphism
\[
 \theta_x:H\longrightarrow H,\qquad h\longmapsto h^{-1}x^{-1}hx=h^{r-1}
\]
has kernel $\CG_H(x)=Z$ and image $N$. Indeed, its image is characteristic in $H$ and the quotient of $G$ by this image is abelian. Hence $n_0=|\ker\theta_x|=\gcd(r-1,n)$ and $m=n/n_0$, which determine $Z$ and $N$ in the cyclic group $H$.

Since $G$ is non-abelian, $N\ne\{1\}$ and $m\ge p$. If $n_0=1$, then $x^p\in\CG_H(x)=\{1\}$, so $G=\langle x\rangle\ltimes H$ and $\ord(x)=p$. If $p\mid n$, then $x$ centralizes the subgroup of $H$ of order $p$ since its automorphism group has order $p-1$. This contradicts $\CG_H(x)=\{1\}$, so $\gcd(p(r-1),n)=1$.

\textup{(ii)} For the decomposition, see also \cite[Lemma~3.1(ii)]{qgl}. In $G/N$ the Sylow subgroups for primes other than $p$ lie in the cyclic subgroup $H/N$. The Sylow $p$-subgroup is also cyclic, for otherwise $G$ would have a quotient isomorphic to $C_p^2$. Choose $c$ with $G/N=\langle cN\rangle\cong C_{pn_0}$. Then $H=\langle c^p\rangle N$ and $c^p\in\CG_H(c)=Z=\ker\theta_c$. Hence
\[
 N=\theta_c(H)=\theta_c(\langle c^p\rangle N)=\theta_c(\langle c^p\rangle)\theta_c(N)=\theta_c(N).
\]
Thus $\theta_c$ is injective on $N$, so $N\cap Z=\{1\}$ and $\langle c\rangle\cap N=\{1\}$. It follows that $G=\langle c\rangle\ltimes N$ and $H=Z\times N$ with $Z=\langle c^p\rangle$. Since $H$ is cyclic, $\gcd(m,n_0)=1$. Conjugation by $c$ has order $p$ on $N$ and fixes only $1$. Its restriction to each subgroup of prime order $q$ therefore has order $p$, giving $p\mid q-1$.

\textup{(iii)} The cyclic subgroup $\varphi(H)$ of $C_p^2$ has order at most $p$ and index at most $|G/H|=p$. Hence $|\varphi(H)|=p$. Since $H$ is cyclic, $H\cap K=H^p$ has order $n/p=|K|$, so $K=H^p$. Since $G/K$ is abelian, $N\le K$. Hence $n/p\ge m\ge p$ and $n_0=n/m\le n/p$. For every subgroup $U\le C_p^2$ of order $p$, we have $\varphi^{-1}(U)/K\cong U$ and hence $|\varphi^{-1}(U)|=p|K|=n$.
\end{proof}

Unless otherwise stated, we retain the notation of Lemma~\ref{lem:structure}. In particular,
\[
 N=G',\qquad Z=\ZG(G),\qquad m=|N|,\qquad n_0=|Z|,\qquad n=mn_0.
\]
Suppose that $n_0>1$ and that $S$ is a sequence of length $\EE(G)-1$ over $G$ with $1\notin\Pi_{|G|}(S)$. Lemmas~\ref{lem:split-concentration} and~\ref{lem:quotient-concentration} bound the number of terms of $S$ outside a suitable cyclic subgroup $H$ of index $p$, according as $G/N$ is cyclic or not. Proposition~\ref{outside} then shows that exactly $p-1$ terms lie outside $H$.

\Needspace{9\baselineskip}
We first consider the case in which $G/N$ is cyclic.

\begin{lemma}\label{lem:split-concentration}
Suppose that $n_0>1$ and that $G$ has no quotient isomorphic to $C_p^2$. Let $S$ be a sequence of length $\EE(G)-1$ over $G$ such that $1\notin\Pi_{|G|}(S)$. Then $H=ZN$ is cyclic of order $n$ and
\[
 |S_{G\setminus H}|\le (1-1/p)(n-n_0).
\]
\end{lemma}
\begin{proof}
By Lemma~\ref{lem:structure}\textup{(ii)}, $H=Z\times N$ and $G/N\cong C_{pn_0}$. For $u\in H\setminus Z$ we have $\CG_G(u)=H$, so $|u^G|=p$. In particular, every nonidentity element of $N$ has $p$ conjugates. Let $\nu$ be the maximum number of disjoint $p$-product-$Z$ subsequences of $S$. We first show that
\begin{equation}\label{eq:central-subsequences}
 \nu\le(m+1)n_0-3.
\end{equation}
Indeed, $G/Z\cong C_p\ltimes C_m$ is non-abelian. By Theorem~\ref{thm:direct},
\[
 |S|-\EE(G/Z)-p(m+1)(n_0-1)=(m-p)(n_0-1)-1\ge0.
\]
Thus \eqref{eq:central-subsequences} follows from Lemma~\ref{lem:product-lift} with subgroup $Z$, $b=p$ and $k=m$.

\proofheading{Case 1.}{$m>3$.}
Suppose to the contrary that $|S_{G\setminus H}|>(1-1/p)(n-n_0)$. Put $b=pn_0$. By Lemma~\ref{lem:structure}\textup{(ii)}, $m$ is odd and $p\mid m-1$, so $(m-1)/p\ge2$. Since $n_0\ge p$, we have
\[
 |S_{G\setminus H}|\ge (p-1)\frac{m-1}{p}n_0+1
 \ge 2(p-1)n_0+1\ge b+(p-1)^2.
\]
Let $S_0$ be a subsequence of $S_H$ with $|S_0|=\max\{0,2b-1-|S_{G\setminus H}|\}$. Then $|S_0\bm\cdot S_{G\setminus H}|\ge2b-1$, so Theorem~\ref{thm:egz} in $G/N\cong C_b$ gives a $b$-product-$N$ subsequence $T_0$ of $S_0\bm\cdot S_{G\setminus H}$. Since
\[
 |(T_0)_{G\setminus H}|\ge b-|S_0|\ge(p-1)^2+1,
\]
some coset $xH\ne H$ contains at least $p$ terms of $T_0$. Choose $T_{0,1}\mid (T_0)_{xH}$ of length $p$. Then $\pi(T_{0,1})\subseteq H$.

Put $\ell=m+(m-1)/p-2$. Since $|S|-\ell b=2b+n_0+p-3\ge2b-1$, repeated applications of Theorem~\ref{thm:egz} in $G/N$ give disjoint $b$-product-$N$ subsequences $T_1,\ldots,T_\ell$ of $S\bm\cdot T_0^{[-1]}$.

By Theorem~\ref{thm:egz} in $G/H$, we can decompose each of $T_0\bm\cdot T_{0,1}^{[-1]},T_1,\ldots,T_\ell$ into disjoint $p$-product-$H$ subsequences, since the last $p$ terms also have product in $H$. Split each such subsequence over $H$ into single terms. Thus $T_i=T_{i,1}\bm\cdot\ldots\bm\cdot T_{i,\ell_i}$ for $i\in[0,\ell]$, with $T_{0,1}$ as above. Choose $u_{ij}\in\pi(T_{i,j})\cap H$ and put
\[
 A_i=\prod_{j=1}^{\ell_i}u_{ij}^G.
\]
We have $\prod_{j=1}^{\ell_i}u_{ij}\in A_i\cap\pi(T_i)$. As $\pi(T_i)\subseteq N$ and conjugation preserves every $N$-coset, $A_i$ is a $G$-invariant subset of $N$.

Since $T_{0,1}$ is over $xH$, the set $W$ in Lemma~\ref{lem:insertion} meets all $p$ cosets $H,xH,\ldots,x^{p-1}H$. By part~\textup{(i)} of that lemma, we can insert the remaining subsequences $T_{0,j}$ and all the subsequences $T_{i,j}$ from any $m-1$ of $T_1,\ldots,T_\ell$, choosing a conjugate of each $u_{ij}$ independently. Since $mb=|G|$, this gives
\[
 A_0\Pi^{m-1}(A_1,\ldots,A_\ell)\subseteq\Pi_{|G|}(S).
\]
\Needspace{4\baselineskip}
For each proper subgroup $U<N$, at most $m+|U|-2$ of the sets $A_0,\ldots,A_\ell$ lie in $U$. Otherwise, choose one element of $A_i\cap\pi(T_i)$ for each of $m+|U|-1$ such indices. Since $|U|\mid m$, Olson's theorem gives $m$ of these elements with product $1$. The corresponding $T_i$ would then give a $|G|$-product-one subsequence of $S$.

We now apply Lemma~\ref{lem:invariant-sets} to $N$ with $\Gamma$ the image of $G$ in $\operatorname{Aut}(N)$ under conjugation, $d=p$ and $k=m$. Exactly $m-1$ sets $A_i$ are $\{1\}$, and each of the remaining $(m-1)/p$ sets has exactly $p$ nonidentity elements. Each $A_i$ has trivial stabilizer in $N$ and hence in $H$, since $A_i\subseteq N$. If $c_i$ counts the subsequences $T_{i,j}$ with $u_{ij}\notin Z$, then Kneser's Theorem in $H$ gives
\[
 1+(p-1)c_i\le |A_i|\le p+1.
\]
For each of the $m-1$ indices $i$ with $A_i=\{1\}$, we have $1\in\pi(T_i)$ and $c_i=0$. Each $T_{i,j}$ is either a single term in $Z$ or a $p$-product-$Z$ sequence. Thus we obtain $|T_i|/p=n_0$ disjoint $p$-product-$Z$ subsequences of $T_i$.

For each remaining $i$, we claim that the subsequences $T_{i,j}$ with $u_{ij}\notin Z$ have total length at most $p$. Otherwise $c_i=p=2$, $|A_i|=3$ and $1\in A_i$. Since the two subsequences have total length greater than $p=2$, at least one of them, say $T_{i,j}$, has length two. Thus both terms of $T_{i,j}$ lie outside $H$. The corresponding set $W$ meets both cosets of $H$. Inserting the remaining subsequences $T_{i,j}$ as above gives $1\in A_i\subseteq\pi(T_i)$. Together with the $m-1$ sequences $T_j$ for which $A_j=\{1\}$, this gives a $|G|$-product-one subsequence, a contradiction. For each such $i$, the subsequences $T_{i,j}$ with $u_{ij}\in Z$ have total length at least $pn_0-p=p(n_0-1)$. Therefore, we can get at least $n_0-1$ disjoint $p$-product-$Z$ subsequences of $T_i$. Summing over $i$ gives
\[
 \nu\ge(m-1)n_0+\frac{m-1}{p}(n_0-1)\ge(m+1)n_0-2,
\]
contrary to \eqref{eq:central-subsequences}. This proves the desired bound in Case~1.

\proofheading{Case 2.}{$m=3$.}
Now $p=2$, $|G|=6n_0$, $|S|=9n_0-1$ and $G/Z\cong S_3$. Delete $\nu$ disjoint $2$-product-$Z$ subsequences. By \eqref{eq:central-subsequences} at least $n_0+5$ terms remain. In their image in $S_3$, the identity and each transposition occur at most once. Hence $|S_{H\setminus Z}|\ge n_0+1$.

We prove that $|S_{G\setminus H}|\le 1$, which implies the lemma since $(1-1/p)(n-n_0)=n_0$. Suppose to the contrary that $|S_{G\setminus H}|\ge 2$. Write $F=G/N\cong C_{2n_0}$ additively. Let $U$ be a subgroup of $G$ containing $N$. Since $|G'|=|N|=3$ and $1\notin\Pi_{|G|}(S)$, Lemma~\ref{lem:coset-bound} with $k=1$ gives
\begin{equation}\label{eq:coordinate-bound}
 |S_{gU}|\le |G|+|U|-2=6n_0+|U|-2\qquad\text{for every }g\in G.
\end{equation}

\begin{claim}
We can write $S=T\bm\cdot R$ with $|T|=3$ so that the following hold.
\begin{enumerate}[label=\textup{(\roman*)},nosep]
\item $\pi(T)$ is a coset of $N$.
\item $R$ meets both cosets of $H$.
\item $|R_{gN}|\le 6n_0-1$ for every $g\in G$.
\end{enumerate}
\end{claim}

\begin{proof}[Proof of the claim]
By \eqref{eq:coordinate-bound} with $U=N$, we have $|S_{gN}|\le 6n_0+1$ for all $g\in G$. Since $|S|<2|G|$, at most one $N$-coset $Q$ satisfies $|S_Q|\ge 6n_0$.

If $Q$ exists and lies outside $H$, take two distinct elements of $S_Q$ and one term of $S_{H\setminus Z}$ to form $T$. Otherwise, take one term outside $H$ and two from $S_{H\setminus Z}$, using as many terms from $Q$ as possible if it exists.

For \textup{(ii)}, at most two terms of $T$ lie in $H$, so $|R_H|\ge |S_{H\setminus Z}|-2\ge n_0-1\ge1$. If $T$ has only one term outside $H$, then $|R_{G\setminus H}|=|S_{G\setminus H}|-1\ge1$ by assumption. Otherwise both terms outside $H$ come from $Q$, so $|R_{G\setminus H}|\ge |S_Q|-2\ge 6n_0-2$. Thus $R$ meets both cosets of $H$.

For \textup{(iii)}, it suffices to consider $Q$ if it exists. If $Q$ lies outside $H$, then $|T_Q|=2$. If $Q\subseteq H=Z\times N$, then $|Q\cap Z|=1$ and $|S_{Q\setminus Z}|\ge |S_Q|-(6n_0-1)$, since $g^{|G|}=1$ implies $\vv_g(S)<|G|$ for all $g\in G$. Our choice of $T$ then gives $|T_Q|=\min\{2,|S_{Q\setminus Z}|\}$. Since $|S_Q|-(6n_0-1)$ is either $1$ or $2$, in both cases we obtain
\[
 |T_Q|\ge |S_Q|-(6n_0-1)\qquad\text{and hence}\qquad |R_Q|=|S_Q|-|T_Q|\le 6n_0-1.
\]

For \textup{(i)}, write $T=x\bm\cdot(za)\bm\cdot y$ with $x\notin H$, $z\in Z$ and $1\ne a\in N$. Either $y\in H\setminus Z$ or $x^{-1}y\in N\setminus\{1\}$. Since $\CG_H(x)=Z$ and $N\cap Z=\{1\}$, we have $xy\ne yx$ and $\{xa,ax\}=xN\setminus\{x\}$. All products of $T$ lie in $zxyN$ since $G/N$ is abelian. The sets $z\{xa,ax\}y$ and $zy\{xa,ax\}$ omit only $zxy$ and $zyx$, respectively, from this coset. Hence $\pi(T)=zxyN$.
\end{proof}

Fix $T,R$ as in the claim and put $r=|G|-|T|=6n_0-3$ and $P=\Sigma_r(\varphi_N(R))$. By \textup{(i)}, $\pi(T)=\varphi_N^{-1}(\sigma(\varphi_N(T)))$. Thus $-\sigma(\varphi_N(T))\notin P$, for otherwise some $u\in\Pi_r(R)$ would satisfy $u^{-1}\in\pi(T)$, giving $1\in\Pi_{|G|}(S)$. Hence $M=\Stab(P)<F$ and
\[
 \frac{|P|}{|M|}\le |F/M|-1\le 2n_0-1\le 3n_0-1=\min\{r,|R|-r\}.
\]
Regarding each term of $\varphi_N(R)$ as a singleton, we have $\sum_{Q\in F/M}|V_Q|=|R|\ge r+|P|/|M|$. Thus Corollary~\ref{cor:dgm} gives a coset $Q'\in F/M$ such that
\[
 |R_{\varphi_N^{-1}(Q')}|\ge |R|-\frac{|P|}{|M|}+1\ge |R|-|F/M|+2=9n_0-2-|F/M|.
\]
If $|F/M|=2$, then $R$ lies in one coset of $H=\varphi_N^{-1}(2F)$, contrary to \textup{(ii)}. If $|F/M|=2n_0$, then $|R_{gN}|\ge 7n_0-2\ge 6n_0$ for some $g\in G$, contrary to \textup{(iii)}. Thus $4\le |F/M|\le n_0$ since $|F/M|$ divides $2n_0$ and $3\nmid n_0$. Let $U=\varphi_N^{-1}(M)$ and write $\varphi_N^{-1}(Q')=gU$. Then $N\le U$ and $|U|=6n_0/|F/M|\le 3n_0/2$. By \eqref{eq:coordinate-bound},
\[
 8n_0-2\le |R_{gU}|\le |S_{gU}|\le 6n_0+3n_0/2-2,
\]
a contradiction. Hence at most one term lies outside $H$.
\end{proof}

\Needspace{9\baselineskip}
For groups with a quotient isomorphic to $C_p^2$, we can dispense with the assumption that $G$ has a cyclic subgroup of index $p$.

\begin{lemma}\label{lem:quotient-concentration}
Let $G$ be a finite non-abelian group and let $p$ be the smallest prime divisor of $|G|$. Suppose that $\varphi:G\to C_p^2$ is an epimorphism with kernel $K$. Let $S\in\FF(G)$ satisfy
\[
 |S|\ge |G|+p|K|+p-3\qquad\text{and}\qquad 1\notin\Pi_{|G|}(S).
\]
Then there exists a cyclic subgroup $H$ of $G$ with $K\le H\triangleleft G$ and $|G/H|=p$ such that
\[
 |S_{G\setminus H}|\le3p-4.
\]
\end{lemma}
\begin{proof}
Since $G$ is non-abelian, $K\ne\{1\}$ and $|K|\ge p$. By Kemnitz's theorem \cite{kemnitz}, every $4p-3$ terms of $S$ contain a $p$-product-$K$ subsequence. Since
\[
 |S|\ge \big((p+1)|K|-3\big)p+4p-3,
\]
Lemma~\ref{lem:product-subsequences}\textup{(ii)} applies to $K\triangleleft G$ with $k=b=p$ and $s=4p-3$. Thus $K$ is cyclic. Since $G/K$ is abelian, any two disjoint $p$-product-$K$ subsequences of $S$ extend to a family of $(p+1)|K|-2$ disjoint ones, so their terms together with $K$ generate an abelian subgroup.

Suppose that two such disjoint subsequences contain terms $u$ and $v$, respectively, with $uK\ne vK$. We may assume $u\notin K$. Then $H=\langle K,u\rangle$ is abelian of index $p$. Since $G$ is non-abelian, $\CG_G(H)=H$. The last assertion of Lemma~\ref{lem:product-subsequences} gives
\[
 |S_{G\setminus H}|\le (4p-3)-p-1=3p-4.
\]

If no such pair exists, the $(p+1)|K|-2$ disjoint $p$-product-$K$ subsequences given by the lemma are all over one coset $xK$ with $x$ centralizing $K$. Applying Lemma~\ref{lem:coset-bound} in the abelian group $\langle K,x\rangle$, we obtain
\[
 |G|+p(|K|-2)=p\big((p+1)|K|-2\big)\le |S_{xK}|\le |G|+|K|-2.
\]
Thus $(p-1)(|K|-2)\le0$, forcing $|K|=p=2$. Each other $K$-coset contains at most one term of $S$, since two such terms would form a $2$-product-$K$ subsequence disjoint from those over $xK$. Choose a subgroup $U\le C_2^2$ of order $2$ containing $\varphi(x)$. Then $H=\varphi^{-1}(U)$ contains $xK$, so at most $2=3p-4$ terms of $S$ lie outside $H$.

In both cases $H\triangleleft G$ since $G/K$ is abelian. Suppose that $H$ is not cyclic. As $K$ is cyclic of index $p$ in $H$, Theorem~\ref{thm:direct} gives
\[
 \lambda=(p-1)|H|+\EE(H)-1=|G|+|K|+p-3.
\]
Now $|S|-\lambda\ge(p-1)|K|\ge3p-4\ge p$, so $|S_H|\ge\lambda$ and $|S|\ge\EE(G/H)+\lambda-p+1$. Lemma~\ref{lem:product-lift} with $b=1$ and $k=p$ gives $1\in\Pi_{|G|}(S)$, a contradiction.
\end{proof}

\Needspace{10\baselineskip}
To sharpen the preceding bounds, we apply Lemma~\ref{lem:insertion} to a longest product-$H$ subsequence of $S_{G\setminus H}$.

\begin{proposition}\label{outside}
Let $G$ be a finite non-abelian group with nontrivial center $Z$ and let $H$ be an abelian normal subgroup of index $p$, where $p$ is the smallest prime divisor of $|G|$. Put $n=|H|$ and $n_0=|Z|$. Let $k\ge2$ be an integer and let $S\in\FF(G)$ have length $(k+1)n+p-3$ with $1\notin\Pi_{kn}(S)$. If
\[
 |S_{G\setminus H}|\le p-1+(1-1/p)(n-n_0),
\]
then $\varphi_H(S_{G\setminus H})$ is product-one free and $|S_{G\setminus H}|=p-1$.
\end{proposition}
\begin{proof}
Since $H$ is abelian of prime index and $G$ is non-abelian, $Z<H$ and $\CG_G(x)=H$ for $x\in H\setminus Z$. Thus $n_0\ge p$ and $n-n_0\ge(p-1)n_0\ge p(p-1)$. The hypothesis gives $|S_{G\setminus H}|\le n-n/p$. Thus
\[
 kn+p+n/p-3\le b=|S_H|=(k+1)n+p-3-|S_{G\setminus H}|\le (k+1)n-2,
\]
where the last inequality follows from Lemma~\ref{lem:coset-bound} applied in the abelian group $H$. In particular, $|S_{G\setminus H}|\ge p-1$.

Let $T$ be a longest product-$H$ subsequence of $S_{G\setminus H}$, allowing the empty sequence. Its complement in $S_{G\setminus H}$ has product-one free image, so $|S_{G\setminus H}|-|T|\le p-1$. It suffices to prove that $T$ is empty.

Suppose $T$ is nonempty. Choose a coset $xH$ of maximum multiplicity $q$ in $\varphi_H(T)$ and place its $q$ terms last in $T$. For this ordering of $T$, the set $W$ in Lemma~\ref{lem:insertion} meets each of the cosets $H,xH,\ldots,x^qH$. Putting $h=|\varphi_H(W)|$, we obtain
\[
 |T|\le q(p-1),\qquad h\ge\min\{q+1,p\}.
\]

Write $R=S_H=x_1\bm\cdot\ldots\bm\cdot x_b$ and let $r=kn-|T|$. Then $n-1\le r\le\min\{b,kn-1\}$. Let $A_1,\ldots,A_b$ be as in Lemma~\ref{lem:insertion}. Since $T$ is product-$H$ and $1\notin\Pi_{kn}(S)$, part~\textup{(i)} of that lemma gives $\Pi^r(A_1,\ldots,A_b)\ne H$.

For each $x_i\notin Z$, we have $\CG_G(x_i)=H$, so $|A_i|=|\varphi_H(W)|=h$. Lemma~\ref{lem:coset-bound} applied to the subgroup $Z$ of $H$ gives $|S_Z|\le kn+n_0-2$. Since $b\ge kn+p+n/p-3$, Corollary~\ref{cor:insertion} now yields
\[
\begin{aligned}
 (h-1)(n-n_0+p-1-|S_{G\setminus H}|)&\le (h-1)|S_{H\setminus Z}|\\
 &\le (k+1)n-3-b=|S_{G\setminus H}|-p.
\end{aligned}
\]
Thus $|S_{G\setminus H}|\ge p-1+(1-1/h)(n-n_0)+1/h$, so $h<p$ by hypothesis. Since $q\le h-1$ and $n-n_0\ge p(p-1)\ge h(p-1)$, we obtain
\[
 |S_{G\setminus H}|\le p-1+|T|\le p-1+(h-1)(p-1)
 \le p-1+(1-1/h)(n-n_0),
\]
a contradiction.
\end{proof}

\Needspace{12\baselineskip}
\section{Proof of Theorem \ref{thm:inverse}}\label{sec:main-proof}

\begin{proof}[\normalfont\bfseries Proof of Theorem~\ref{thm:inverse}]
\textup{(ii)} Put $n_0=|\ZG(G)|$ and suppose that $|S|=\EE(G)-1$ and $1\notin\Pi_{|G|}(S)$. If $n_0=1$, the assertion follows from Lemma~\ref{lem:structure}\textup{(i)} and \cite[Theorem~1.2]{quli}, including the exception for $S_3$.

Suppose $n_0>1$. If $G$ has no quotient isomorphic to $C_p^2$, take $H$ from Lemma~\ref{lem:split-concentration}. Otherwise take $H$ from Lemma~\ref{lem:quotient-concentration}, since the kernel of any epimorphism $G\to C_p^2$ has order $n/p$. In either case $H$ is cyclic of order $n$ and
\[
 |S_{G\setminus H}|\le\max\{(1-1/p)(n-n_0),3p-4\}
 \le p-1+(1-1/p)(n-n_0),
\]
since $n-n_0=(m-1)n_0\ge p(p-1)$ and $3p-4\le p(p-1)$. By Proposition~\ref{outside} with $k=p$, the sequence $T=S_{G\setminus H}$ has length $p-1$ and $\varphi_H(T)$ is product-one free. Since $|S_H|=(p+1)n-2$, Lemma~\ref{cyclic-free}\textup{(ii)} gives the two multiplicities in \eqref{E}. By Lemma~\ref{cyclic-free}\textup{(i)}, $\varphi_H(T)$ consists of $p-1$ copies of a generator of $G/H$, proving \eqref{E}.

\Needspace{8\baselineskip}
Conversely, if $S$ has the form \eqref{E}, projection onto $G/H$ shows that every product-one subsequence lies in $H$. If $W\mid S_H$ has length $pn$ and $j=\vv_a(W)$, then
\[
 (k_1-1)n+1=pn-(k_2n-1)\le j\le k_1n-1.
\]
Thus $n\nmid j$ and the product of $W$ is $(ab^{-1})^j\ne1$. In $S_3$ the three distinct transpositions form a product-one free sequence, since a product of two distinct transpositions is a $3$-cycle and a product of odd length is odd. Adjoining five copies of $1$ gives the exceptional sequence in \textup{(ii)}.

\Needspace{8\baselineskip}
\textup{(i)} Let $|S|=\dd(G)$ and put $S^*=1^{[|G|-1]}\bm\cdot S$. By Theorem~\ref{thm:direct}, $|S^*|=\EE(G)-1$. Since $|S|<|G|$, $S$ is product-one free if and only if $S^*$ contains no product-one subsequence of length $|G|$.
If $S^*$ has the form \eqref{E}, then $\vv_1(S^*)\ge pn-1$ forces $b=1$, $k_2=p$ and $k_1=1$. Deleting the added copies of $1$ gives \eqref{D}, and adjoining them reverses this step. The two exceptional sequences over $S_3$ correspond in the same way.

It remains to prove the uniqueness of $H$ in \eqref{D} and \eqref{E}. Since $G$ is non-abelian and $p$ is the smallest prime divisor of $|G|$, we have $n>p$. Thus any subgroup of order $n$ containing all but at most $p-1$ terms of $S$ contains every element of multiplicity at least $n-1$. In \eqref{D} it contains $y$, and in \eqref{E} it contains both $a$ and $b$, hence also $ab^{-1}$. In either case it contains a generator of $H$ and therefore equals $H$.
\end{proof}

\raggedbottom

\end{document}